\documentclass[11pt]{article}
\usepackage{amsmath,amssymb,amsthm,xcolor,graphicx}
\usepackage[letterpaper,hmargin=1.10in,vmargin=1.02in]{geometry}
\usepackage{float}
\usepackage[hidelinks]{hyperref}
\newtheorem{theorem}{Theorem}
\newtheorem{lemma}[theorem]{Lemma}
\newtheorem{proposition}[theorem]{Proposition}
\newtheorem{corollary}[theorem]{Corollary}
\title{Sharp bounds on the strong clique number\\ of graphs with excluded minors}
\author{%
  Jian Lu\\[-0.15ex]
  {\small School of Statistics and Applied Mathematics}\\[-0.15ex]
  {\small Anhui University of Finance \& Economics, Bengbu 233030, P.R. China}\\[-0.15ex]
  {\small \href{mailto:lujianmath@163.com}{lujianmath@163.com}}\\[0.65ex]
  Xiang-Feng Pan\\[-0.15ex]
  {\small School of Mathematical Sciences}\\[-0.15ex]
  {\small Anhui University, Hefei 230601, P.R. China}\\[-0.15ex]
  {\small \href{mailto:xfpan@ahu.edu.cn}{xfpan@ahu.edu.cn}}}
\hypersetup{pdfauthor={Jian Lu and Xiang-Feng Pan}}
\date{}
\begin{document}
\maketitle

\begin{abstract}
A strong clique in a graph is a set of edges such that any two share an
endpoint or have endpoints joined by an edge. Cames van Batenburg
et~al.\ (\emph{J. Graph Theory}, 2022) proved that every \(K_k\)-minor-free
simple graph of maximum degree \(\Delta\) has strong clique number at most
\((k-1)(\Delta+1)\) and constructed examples with strong clique number
\((k-1)\Delta-(k-2)\). We show that their construction is extremal for
\(k\ge5\) and sufficiently large \(\Delta\). In addition, for
\(K_{s,t}\)-minor-free simple graphs with \(2\le s\le t\) and sufficiently
large \(\Delta\), we prove a sharp upper bound of the form
\((s+t-1)\Delta-c_{s,t}\) on the strong clique number and determine
\(c_{s,t}\) explicitly. These results yield sharp bounds on the strong chromatic index
of weakly chordal graphs with the same excluded minors.
\end{abstract}


\section{Introduction}

A \emph{strong edge-colouring} of a graph \(G\) assigns different
colours to any two edges that share an endpoint or are joined by a third
edge. The least number of colours required is the \emph{strong chromatic
index} \(\chi'_2(G)\), equivalently the chromatic number of the square
\(L(G)^2\) of the line graph of \(G\). A \emph{strong clique} in \(G\)
is a set of edges in which any two share an endpoint or are joined by
an edge of \(G\). Its maximum size is the \emph{strong clique number}
\(\omega'_2(G)=\omega(L(G)^2)\). The edges in a strong clique must
receive distinct colours, so \(\omega'_2(G)\le\chi'_2(G)\).

We write \(\Delta(G)\) for the maximum degree of \(G\) and abbreviate
it to \(\Delta\) when the graph is clear from the context.
Faudree, Schelp, Gy\'arf\'as and Tuza~\cite{FaudreeEtAl}
conjectured that every loopless multigraph of maximum degree \(\Delta\)
has strong clique number at most \(\Delta^2+\lfloor\Delta/2\rfloor^2\).
\'Sleszy\'nska-Nowak~\cite{SleszynskaNowak} proved the upper bound
\(3\Delta^2/2\) for simple graphs, and Faron and Postle~\cite{FaronPostle}
improved it to \(4\Delta^2/3\). Kumar, Mohar and
Pragada~\cite{KumarMoharPragada} lowered this bound to
\((2607/1987)\Delta^2\) in a preprint.
Lu et~al.~\cite{LuEtAlStrongClique} give a proof of the
strong clique conjecture in a preprint.

Structural restrictions yield stronger bounds. Faudree
et~al.~\cite{FaudreeEtAl} proved the sharp strong clique
bound \(\Delta^2\) for bipartite multigraphs. Faron and
Postle~\cite{FaronPostle} later obtained it as a consequence of a
stronger Ore-degree bound. Excluding an even
cycle yields linear bounds: Cames van Batenburg, Kang and Pirot~\cite{CVBKP19}
proved the sharp bound \(3(\Delta-1)\) for \(C_4\)-free graphs when
\(\Delta\ge4\), and Cho et~al.~\cite{ChoEtAl} proved the upper bound
\((2\ell-1)\Delta+(2\ell-1)^2\) for \(C_{2\ell}\)-free graphs when
\(\ell\ge3\) and \(\Delta\ge1\).

We study a different restriction: excluding a fixed minor.
A graph \(G_0\) is a \emph{minor} of \(G\) if it can be obtained from
\(G\) by deleting vertices, deleting edges, and contracting edges.
A graph \(G\) is \(G_0\)-minor-free if it does not contain \(G_0\) as a minor.
Cames van Batenburg et~al.~\cite{CVBJKP22} conjectured that the strong
chromatic index of a \(K_k\)-minor-free simple graph of maximum degree
\(\Delta\) is at most \((k-\tfrac12)\Delta\). They proved the following
bound on the strong clique number.

\begin{theorem}[{Cames van Batenburg et~al.~\cite{CVBJKP22}}]\label{thm:cames-bound}
Every \(K_k\)-minor-free simple graph \(G\) of maximum degree \(\Delta\)
satisfies \(\omega'_2(G)\le(k-1)(\Delta+1)\).
\end{theorem}

Contracting \(k\) disjoint edges of a strong clique gives a \(K_k\)-minor,
since every pair of these edges is joined by an edge.
Cames van Batenburg et~al.~\cite{CVBJKP22}
improved the bound to \((k-1)\Delta\) when \(\Delta\ge2k-1\).
The same paper gives \(K_k\)-minor-free examples with strong clique number
\((k-1)\Delta-(k-2)\). Our first result shows that
these examples are extremal for \(k\ge5\) and sufficiently large \(\Delta\).
From this point on, all graphs are finite and simple.

\begin{theorem}\label{thm:complete}
Let \(k\ge5\) be an integer and let \(G\) be a \(K_k\)-minor-free
graph of maximum degree \(\Delta\ge2k\). Then
\[
 \omega'_2(G)\le(k-1)\Delta-(k-2).
\]
For every \(k\) and \(\Delta\) in this range the bound is attained.
\end{theorem}

For \(k=4\) and \(\Delta\ge3\), Wang, Wang and Wang~\cite{WangWangWang}
proved the bound \(\chi'_2(G)\le 3\Delta-2\) for \(K_4\)-minor-free
graphs. This also bounds the strong clique number, with equality
given by Proposition~\ref{prop:construction} with parts of sizes \(2\)
and \(1\).

Since \(K_{s+t}\) contains \(K_{s,t}\), the earlier bound
\((k-1)\Delta\) with \(k=s+t\) gives \(\omega'_2(G)\le(s+t-1)\Delta\)
for \(K_{s,t}\)-minor-free graphs with \(\Delta\ge 2(s+t)-1\). For \(s=2\) and \(t\in\{2,3\}\), the sharp additive term is already known. Cames van Batenburg, Kang and Pirot~\cite{CVBKP19} proved the bound \(3(\Delta-1)\) for the larger class of graphs without a \(4\)-cycle as a subgraph, provided \(\Delta\ge4\). Qin, L\"u and Li~\cite{QinLuLi} proved the stronger assertion \(\chi'_2(G)\le4\Delta-6\) for \(K_{2,3}\)-minor-free graphs with \(\Delta\ge3\). The next theorem places the two exact strong clique bounds in a common formula for complete bipartite minors.

Write \(e(G)=|E(G)|\). For integers \(2\le s\le t\), let \(G_{s,t}\)
be the complete multipartite graph of order \(s+t-1\) whose parts
have size \(s-1\), with at most one smaller part. Set
\begin{equation}\label{eq:threshold}
 \Delta^*(s,t)=
 \max\left\{2(s+t-1)+1+\left\lceil\frac{e(G_{s,t})}{s+t-1}\right\rceil,\
 e(G_{s,t})+\max\{s,3\}\right\}.
\end{equation}

\begin{theorem}\label{thm:bip}
Let \(2\le s\le t\) be integers and let \(G\) be a \(K_{s,t}\)-minor-free
graph of maximum degree \(\Delta\ge\Delta^*(s,t)\). Then
\[
 \omega'_2(G)\le (s+t-1)\Delta-e(G_{s,t}).
\]
For every \(s,t,\Delta\) in this range the bound is attained.
\end{theorem}

The matching observation bounds the size of a matching in a strong
clique. We use this bound to find a vertex cover of its edges. Cames van
Batenburg et~al.~\cite{CVBJKP22} used a connected set disjoint from a
matching in a strong clique as an additional branch set. Here we obtain
such a set from a tree in the complement of the graph induced by the
cover, and then choose a matching that avoids this set. For a complete
excluded minor, the tree spans the cover. For a complete bipartite
excluded minor, a tree in a sufficiently large component suffices.
Bounding the orders of these components forces at least
\(e(G_{s,t})\) edges inside the cover.
Section~\ref{sec:consequences} gives a common construction attaining both
bounds and applies the results to weakly chordal graphs.

\section{Preliminaries}
\subsection{Matchings and vertex covers}
Let \(G\) be a simple graph. A \emph{matching} in \(G\) is a set of edges no two of which share
an endpoint. The \emph{matching number} \(\nu(G)\) is the maximum
size of a matching in \(G\).
For a vertex \(v\) of \(G\), let \(N_G(v)\) be its neighbourhood and
\(d_G(v)=|N_G(v)|\) its degree. We write \(\delta(G)\) for the
minimum degree of \(G\).
We write \(G[U]\) for the subgraph induced by \(U\), and
\(\overline G\) for the complement of \(G\). A \emph{vertex cover} of
\(G\) is a set \(U\subseteq V(G)\) such that every edge of \(G\) has at
least one endpoint in \(U\).

We use the equivalent characterization of minors by branch sets.
A graph \(G_0\) is a minor of \(G\) if and only if one can assign a
nonempty set of vertices of \(G\), called a \emph{branch set}, to
each vertex of \(G_0\) so that the branch sets are pairwise disjoint,
each induces a connected subgraph of \(G\), and the branch sets of
the endpoints of each edge of \(G_0\) are joined by an edge of \(G\).

\begin{lemma}[{Tutte--Berge formula~\cite{LovaszPlummer}}]\label{lem:tutte-berge}
For every graph \(G\),
\[
 \nu(G)=\min_{X\subseteq V(G)}
          \frac{|V(G)|+|X|-o(G-X)}{2},
\]
where \(o(G-X)\) is the number of components of \(G-X\) with an odd
number of vertices.
\end{lemma}

\begin{lemma}\label{lem:edge-count}
Let \(G\) be a simple graph. There is a vertex set \(X\subseteq V(G)\)
with \(|X|\le\nu(G)\) such that
\[
 e(G)\le |X|\Delta+(\nu(G)-|X|)\bigl(2(\nu(G)-|X|)+1\bigr).
\]
Moreover, if \(|X|=\nu(G)\), then \(X\) is a vertex cover.
\end{lemma}

\begin{proof}
Choose a vertex set \(X\subseteq V(G)\) attaining the minimum in
Lemma~\ref{lem:tutte-berge}. Then
\[
 \nu(G)=\frac{|V(G)|+|X|-o(G-X)}2
       =|X|+\frac{|V(G-X)|-o(G-X)}2
       =|X|+\sum_C\left\lfloor\frac{|V(C)|}{2}\right\rfloor,
\]
where \(C\) ranges over the components of \(G-X\). In the last equality,
each odd component contributes its order minus one to the numerator,
whereas each even component contributes its order. In particular,
\(|X|\le\nu(G)\).

Note that at most \(|X|\Delta\) edges have an endpoint in \(X\).
Every component \(C\) has at most \(2\lfloor |V(C)|/2\rfloor+1\)
vertices. Since \(G\) is simple,
\[
 e(C)\le \binom{|V(C)|}{2}
 \le \binom{2\lfloor |V(C)|/2\rfloor+1}{2}
 =\left\lfloor\frac{|V(C)|}{2}\right\rfloor
   \left(2\left\lfloor\frac{|V(C)|}{2}\right\rfloor+1\right).
\]
Summing over the components gives
\[
\begin{aligned}
 \sum_C e(C)
 &\le 2\sum_C\left\lfloor\frac{|V(C)|}{2}\right\rfloor^2
       +\sum_C\left\lfloor\frac{|V(C)|}{2}\right\rfloor\\
 &\le 2\left(\sum_C\left\lfloor\frac{|V(C)|}{2}\right\rfloor\right)^2
       +\sum_C\left\lfloor\frac{|V(C)|}{2}\right\rfloor\\
 &=2(\nu(G)-|X|)^2+(\nu(G)-|X|)\\
 &=(\nu(G)-|X|)\bigl(2(\nu(G)-|X|)+1\bigr).
\end{aligned}
\]
Adding the edges with an endpoint in \(X\) gives the claimed bound on \(e(G)\).
If \(|X|=\nu(G)\), then the sum of the \(e(C)\) is zero, so \(G-X\)
has no edges and \(X\) is a vertex cover.
\end{proof}

\begin{lemma}\label{lem:cover}
Let \(G\) be a simple graph. If
\begin{equation}\label{eq:cover-threshold}
 e(G)>\max\bigl\{(\nu(G)-1)\Delta+3,\ \nu(G)(2\nu(G)+1)\bigr\},
\end{equation}
then \(G\) has a vertex cover of size \(\nu(G)\).
\end{lemma}

\begin{proof}
Take a vertex set \(X\) of \(G\) as in Lemma~\ref{lem:edge-count}. Then
\[
 e(G)\le |X|\Delta+(\nu(G)-|X|)\bigl(2(\nu(G)-|X|)+1\bigr).
\]
The right-hand side is convex in \(|X|\). Thus, if \(|X|\le\nu(G)-1\), then
\[
 e(G)\le\max\bigl\{\nu(G)(2\nu(G)+1),\ (\nu(G)-1)\Delta+3\bigr\},
\]
contrary to \eqref{eq:cover-threshold}. Therefore, \(|X|=\nu(G)\), and
Lemma~\ref{lem:edge-count} shows that \(X\) is a vertex cover.
\end{proof}

\subsection{Matchings and connected branch sets from a cover}
Let \(S\subseteq E(G)\) be a strong clique in a graph \(G\) of maximum
degree \(\Delta\). Let \(G_S=(V(G),S)\) and take a vertex cover \(U\) of
\(G_S\). Every edge of \(S\) has an endpoint in \(U\), but an edge of
\(G\) outside \(S\) need not have an endpoint in \(U\). For \(v\in U\), let
\(A_v=N_{G_S}(v)\setminus U=\{z\notin U:vz\in S\}\).
The sum of the degrees in \(G\) over \(U\) counts each edge inside \(U\)
twice and each edge from \(U\) to \(V(G)\setminus U\) once. Consequently,
\[
 |S|\le\sum_{v\in U}d_G(v)-e(G[U])\le |U|\Delta-e(G[U]).
\]
Hence
\begin{equation}\label{eq:cover-internal-edges}
 e(G_S[U])\le e(G[U])\le |U|\Delta-|S|.
\end{equation}

\begin{theorem}[{Hall's theorem~\cite{LovaszPlummer}}]\label{thm:hall}
Let \((B_i)_{i\in I}\) be a finite family of finite sets.
The family has a system of distinct representatives, that is, pairwise
distinct elements \(x_i\in B_i\) indexed by \(i\in I\), if and only if
\[
 \left|\bigcup_{i\in J}B_i\right|\ge |J|
 \qquad\text{for every }J\subseteq I.
\]
\end{theorem}

The next lemma gives a sufficient condition for choosing distinct
representatives of \((A_v)_{v\in U}\) that avoid a prescribed set of vertices.

\begin{lemma}\label{lem:representatives}
Let \(W\subseteq V(G)\setminus U\). If the inequality
\[
 m(\Delta-|W|-m+1)>|U|\Delta-|S|
       +\min\left\{|U|\Delta-|S|,\binom m2\right\}
\]
holds for every integer \(m\) with \(1\le m\le |U|\), then the indexed
family \((A_v\setminus W)_{v\in U}\) has a system of distinct representatives.
\end{lemma}

\begin{proof}
By Theorem~\ref{thm:hall}, it suffices to show that
\[
 \left|\bigcup_{v\in P}(A_v\setminus W)\right|\ge |P|
 \qquad\text{for every }P\subseteq U.
\]
Suppose the Hall inequality fails for some \(P\subseteq U\) with
\(m=|P|\ge1\). Then
\[
 \left|\bigcup_{v\in P}(A_v\setminus W)\right|\le m-1.
\]
For each \(v\in P\), we have
\(A_v\subseteq W\cup\bigcup_{u\in P}(A_u\setminus W)\), so
\[
 \sum_{v\in P}|A_v|\le m(|W|+m-1).
\]
Since \(P\subseteq U\), \eqref{eq:cover-internal-edges} gives
\(e(G_S[P])\le e(G_S[U])\le |U|\Delta-|S|\).
Also \(e(G_S[P])\le\binom m2\), so
\[
 e(G_S[P])\le\min\{\binom m2,|U|\Delta-|S|\}.
\]

The sum \(\sum_{v\in P}|A_v|\) counts each edge of \(S\) from
\(P\) to \(V(G)\setminus U\) once. Since \(U\) covers \(S\),
every other edge of \(S\) has both endpoints in \(P\) or an endpoint
in \(U\setminus P\). Note that there are at most \((|U|-m)\Delta\)
edges of \(S\) with an endpoint in \(U\setminus P\).
Subtracting the bounds on these two classes gives
\[
 \begin{aligned}
 \sum_{v\in P}|A_v|
 &\ge |S|-(|U|-m)\Delta-e(G_S[P])\\
 &\ge m\Delta-(|U|\Delta-|S|)
          -\min\left\{|U|\Delta-|S|,\binom m2\right\}.
 \end{aligned}
\]
Combining the two bounds gives
\[
 m(\Delta-|W|-m+1)\le |U|\Delta-|S|
   +\min\left\{|U|\Delta-|S|,\binom m2\right\},
\]
contrary to the hypothesis. Thus Hall's condition holds.
\end{proof}

\begin{lemma}\label{lem:neighbour-difference}
Let \(u\) and \(v\) be nonadjacent vertices of \(U\). Then the sets
\(X=A_u\setminus N_G(v)\) and \(Y=A_v\setminus N_G(u)\) are disjoint
and completely joined in \(G\).
\end{lemma}

\begin{proof}
Since \(X\cap N_G(v)=\varnothing\) and \(Y\subseteq N_G(v)\),
the sets are disjoint. Take \(x\in X\) and \(y\in Y\), as in
Figure~\ref{fig:lemma-six}. The disjoint edges \(ux,vy\in S\) must
be joined by one of \(uv,uy,vx,xy\). The hypothesis excludes \(uv\),
the definition of \(Y\) excludes \(uy\), and the definition of \(X\)
excludes \(vx\). Thus \(xy\in E(G)\). This edge is not in \(S\)
because both endpoints lie outside its cover \(U\).
\end{proof}

{\setlength{\intextsep}{3pt}\begin{figure}[H]
\centering
\setlength{\unitlength}{1pt}
\scalebox{0.65}{\begin{picture}(360,150)
\put(0,0){\pdfliteral{q 0.90 g 179.3275 121.4693 m 166.0028 124.7087 148.6356 126.9707 129.4946 127.9597 c 110.3537 128.9486 90.3290 128.6186 72.0367 127.0126 c 53.7444 125.4067 38.0351 122.5996 26.9609 118.9579 c 15.8867 115.3163 9.9626 111.0095 9.9626 106.6002 c 9.9626 102.1910 15.8867 97.8842 26.9609 94.2426 c 38.0351 90.6009 53.7444 87.7938 72.0367 86.1879 c 90.3290 84.5819 110.3537 84.2519 129.4946 85.2408 c 148.6356 86.2298 166.0028 88.4918 179.3275 91.7312 c 168.2966 94.4131 160.4240 97.6709 156.4244 101.2090 c 152.4247 104.7471 152.4247 108.4534 156.4244 111.9915 c 160.4240 115.5296 168.2966 118.7874 179.3275 121.4693 c h f 179.3275 121.4693 m 192.6522 124.7087 210.0195 126.9707 229.1604 127.9597 c 248.3014 128.9486 268.3260 128.6186 286.6183 127.0126 c 304.9106 125.4067 320.6200 122.5996 331.6942 118.9579 c 342.7684 115.3163 348.6924 111.0095 348.6924 106.6002 c 348.6924 102.1910 342.7684 97.8842 331.6942 94.2426 c 320.6200 90.6009 304.9106 87.7938 286.6183 86.1879 c 268.3260 84.5819 248.3014 84.2519 229.1604 85.2408 c 210.0195 86.2298 192.6522 88.4918 179.3275 91.7312 c 190.3584 94.4131 198.2310 97.6709 202.2307 101.2090 c 206.2303 104.7471 206.2303 108.4534 202.2307 111.9915 c 198.2310 115.5296 190.3584 118.7874 179.3275 121.4693 c h f Q}}
{\color{black!72}\linethickness{0.77pt}
\qbezier(206.00,107.00)(206.00,111.38)(198.54,115.42)
\qbezier(198.54,115.42)(191.08,119.46)(177.30,122.56)
\qbezier(177.30,122.56)(163.51,125.65)(145.50,127.33)
\qbezier(145.50,127.33)(127.49,129.00)(108.00,129.00)
\qbezier(108.00,129.00)(88.51,129.00)(70.50,127.33)
\qbezier(70.50,127.33)(52.49,125.65)(38.70,122.56)
\qbezier(38.70,122.56)(24.92,119.46)(17.46,115.42)
\qbezier(17.46,115.42)(10.00,111.38)(10.00,107.00)
\qbezier(10.00,107.00)(10.00,102.62)(17.46,98.58)
\qbezier(17.46,98.58)(24.92,94.54)(38.70,91.44)
\qbezier(38.70,91.44)(52.49,88.35)(70.50,86.67)
\qbezier(70.50,86.67)(88.51,85.00)(108.00,85.00)
\qbezier(108.00,85.00)(127.49,85.00)(145.50,86.67)
\qbezier(145.50,86.67)(163.51,88.35)(177.30,91.44)
\qbezier(177.30,91.44)(191.08,94.54)(198.54,98.58)
\qbezier(198.54,98.58)(206.00,102.62)(206.00,107.00)
\qbezier(350.00,107.00)(350.00,111.38)(342.54,115.42)
\qbezier(342.54,115.42)(335.08,119.46)(321.30,122.56)
\qbezier(321.30,122.56)(307.51,125.65)(289.50,127.33)
\qbezier(289.50,127.33)(271.49,129.00)(252.00,129.00)
\qbezier(252.00,129.00)(232.51,129.00)(214.50,127.33)
\qbezier(214.50,127.33)(196.49,125.65)(182.70,122.56)
\qbezier(182.70,122.56)(168.92,119.46)(161.46,115.42)
\qbezier(161.46,115.42)(154.00,111.38)(154.00,107.00)
\qbezier(154.00,107.00)(154.00,102.62)(161.46,98.58)
\qbezier(161.46,98.58)(168.92,94.54)(182.70,91.44)
\qbezier(182.70,91.44)(196.49,88.35)(214.50,86.67)
\qbezier(214.50,86.67)(232.51,85.00)(252.00,85.00)
\qbezier(252.00,85.00)(271.49,85.00)(289.50,86.67)
\qbezier(289.50,86.67)(307.51,88.35)(321.30,91.44)
\qbezier(321.30,91.44)(335.08,94.54)(342.54,98.58)
\qbezier(342.54,98.58)(350.00,102.62)(350.00,107.00)
}
{\color{black!43}\linethickness{0.55pt}
\qbezier(313.00,34.00)(313.00,37.38)(302.88,40.51)
\qbezier(302.88,40.51)(292.75,43.63)(274.05,46.02)
\qbezier(274.05,46.02)(255.34,48.41)(230.90,49.71)
\qbezier(230.90,49.71)(206.46,51.00)(180.00,51.00)
\qbezier(180.00,51.00)(153.54,51.00)(129.10,49.71)
\qbezier(129.10,49.71)(104.66,48.41)(85.95,46.02)
\qbezier(85.95,46.02)(67.25,43.63)(57.12,40.51)
\qbezier(57.12,40.51)(47.00,37.38)(47.00,34.00)
\qbezier(47.00,34.00)(47.00,30.62)(57.12,27.49)
\qbezier(57.12,27.49)(67.25,24.37)(85.95,21.98)
\qbezier(85.95,21.98)(104.66,19.59)(129.10,18.29)
\qbezier(129.10,18.29)(153.54,17.00)(180.00,17.00)
\qbezier(180.00,17.00)(206.46,17.00)(230.90,18.29)
\qbezier(230.90,18.29)(255.34,19.59)(274.05,21.98)
\qbezier(274.05,21.98)(292.75,24.37)(302.88,27.49)
\qbezier(302.88,27.49)(313.00,30.62)(313.00,34.00)
}
{\linethickness{0.92pt}
\qbezier(93.00,34.00)(103.00,70.50)(113.00,107.00)
\qbezier(93.00,34.00)(136.50,70.50)(180.00,107.00)
\qbezier(267.00,34.00)(223.50,70.50)(180.00,107.00)
\qbezier(267.00,34.00)(257.00,70.50)(247.00,107.00)
\qbezier(113.58,107.60)(115.30,109.31)(117.02,111.02)
\qbezier(119.41,113.28)(121.13,114.84)(122.85,116.39)
\qbezier(125.23,118.45)(126.95,119.85)(128.67,121.25)
\qbezier(131.06,123.09)(132.78,124.34)(134.50,125.59)
\qbezier(136.89,127.21)(138.61,128.31)(140.32,129.40)
\qbezier(142.71,130.81)(144.43,131.75)(146.15,132.69)
\qbezier(148.54,133.89)(150.26,134.68)(151.98,135.46)
\qbezier(154.37,136.45)(156.08,137.08)(157.80,137.71)
\qbezier(160.19,138.48)(161.91,138.96)(163.63,139.44)
\qbezier(166.02,140.00)(167.74,140.32)(169.45,140.65)
\qbezier(171.84,140.99)(173.56,141.16)(175.28,141.33)
\qbezier(177.67,141.46)(179.39,141.47)(181.11,141.49)
\qbezier(183.50,141.41)(185.21,141.27)(186.93,141.13)
\qbezier(189.32,140.83)(191.04,140.54)(192.76,140.25)
\qbezier(195.15,139.74)(196.87,139.29)(198.59,138.85)
\qbezier(200.97,138.12)(202.69,137.52)(204.41,136.92)
\qbezier(206.80,135.98)(208.52,135.23)(210.24,134.47)
\qbezier(212.63,133.32)(214.34,132.41)(216.06,131.50)
\qbezier(218.45,130.14)(220.17,129.08)(221.89,128.01)
\qbezier(224.28,126.43)(226.00,125.22)(227.72,124.00)
\qbezier(230.10,122.21)(231.82,120.84)(233.54,119.47)
\qbezier(235.93,117.46)(237.65,115.94)(239.37,114.41)
\qbezier(241.76,112.19)(243.48,110.51)(245.19,108.83)
}
\put(93.00,34.00){\circle*{5.2}}
\put(267.00,34.00){\circle*{5.2}}
\put(113.00,107.00){\circle*{5.2}}
\put(180.00,107.00){\circle*{5.2}}
\put(247.00,107.00){\circle*{5.2}}
\put(108.00,134.00){\makebox(0,0)[b]{$A_u$}}
\put(252.00,134.00){\makebox(0,0)[b]{$A_v$}}
\put(66.00,107.00){\makebox(0,0){$X$}}
\put(294.00,107.00){\makebox(0,0){$Y$}}
\put(119.00,98.00){\makebox(0,0)[l]{$x$}}
\put(241.00,98.00){\makebox(0,0)[r]{$y$}}
\put(93.00,8.00){\makebox(0,0)[b]{$u$}}
\put(267.00,8.00){\makebox(0,0)[b]{$v$}}
\put(320.00,30.00){$U$}
\end{picture}}
\caption{Illustration of Lemma~\ref{lem:neighbour-difference}. Solid edges belong to \(S\); dashed edges belong to \(E(G)\setminus S\). For \(x\in X\) and \(y\in Y\), the dashed edge \(xy\) is forced.}
\label{fig:lemma-six}
\end{figure}
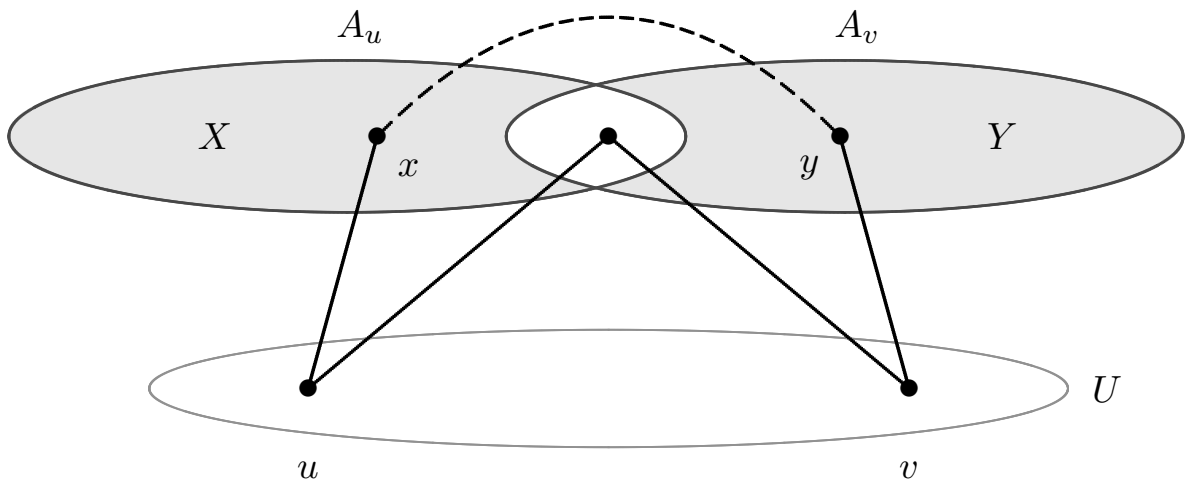}

\begin{lemma}\label{lem:connected-set}
Let \(T\) be a tree in \(\overline{G[U]}\). If
\begin{equation}\label{eq:connected-set}
 \sum_{v\in V(T)}(\Delta-|A_v|)
 -\sum_{uv\in E(T)}\min\{d_{G[U]}(u),d_{G[U]}(v)\}<\Delta,
\end{equation}
then there is a set \(W\subseteq V(G)\setminus U\) such that \(G[W]\)
is connected, \(|W|\le |V(T)|\), and \(W\cap A_v\ne\varnothing\) for
every \(v\in V(T)\).
\end{lemma}

\begin{proof}
Choose an arbitrary vertex \(z\) as the root of \(T\).
We first determine the candidate sets \(B_v\) from the leaves up to the root.
For a leaf \(v\), set \(B_v=A_v\).
For a nonleaf \(v\), once \(B_w\) has been determined for every child
\(w\) of \(v\), let \(B_v\) consist of those \(x\in A_v\) for which,
for every child \(w\), there is a vertex \(y\in B_w\) with
\(x=y\) or \(xy\in E(G)\).

Fix a child \(w\) of \(v\). We count the vertices \(x\in A_v\setminus B_w\)
that have no neighbor in \(B_w\). If \(B_w\subseteq N_G(v)\), every
such \(x\) belongs to \(N_G(v)\setminus(U\cup B_w)\), so there are
at most \(\Delta-d_{G[U]}(v)-|B_w|\) of them. If
\(B_w\not\subseteq N_G(v)\), then \(B_w\setminus N_G(v)\ne\varnothing\).
Since \(vw\notin E(G)\), Lemma~\ref{lem:neighbour-difference} implies
that every vertex \(y\in B_w\setminus N_G(v)\) is adjacent to every
vertex of \(A_v\setminus N_G(w)\). Thus each counted vertex lies in
\(N_G(w)\setminus(U\cup B_w)\), so there are at most
\(\Delta-d_{G[U]}(w)-|B_w|\) of them. In either case, the number of vertices lost
from \(A_v\) because of \(w\) is at most
\(\Delta-|B_w|-\min\{d_{G[U]}(v),d_{G[U]}(w)\}\).
Taking the union of the losses over all children gives
\[
 \Delta-|B_v|
 \le \Delta-|A_v|
 +\sum_{w\text{ a child of }v}
 \bigl(\Delta-|B_w|-\min\{d_{G[U]}(v),d_{G[U]}(w)\}\bigr).
\]
The inequality also holds at a leaf, with an empty sum.
Sum the inequality over all \(v\in V(T)\). Since the root \(z\)
has no parent, all terms \(\Delta-|B_v|\) except \(\Delta-|B_z|\)
cancel, giving
\[
 \Delta-|B_z|\le
 \sum_{v\in V(T)}(\Delta-|A_v|)
 -\sum_{uv\in E(T)}\min\{d_{G[U]}(u),d_{G[U]}(v)\}.
\]
By~\eqref{eq:connected-set}, \(B_z\ne\varnothing\).
Therefore, we can now choose the vertices from the root down, starting with any
\(a_z\in B_z\). Whenever \(a_v\in B_v\) has been chosen, the definition
of \(B_v\) supplies a choice \(a_w\in B_w\) for each child \(w\)
such that \(a_w=a_v\) or \(a_va_w\in E(G)\). Set \(W=\{a_v:v\in V(T)\}\).
Then \(|W|\le |V(T)|\) and \(W\cap A_v\ne\varnothing\) for every
\(v\in V(T)\). Along the path from \(z\)
to any \(v\) in \(T\), consecutive choices are equal or adjacent in
\(G\). Thus every \(a_v\) is connected to \(a_z\) in \(G[W]\).
\end{proof}

\section{Proofs of the sharp bounds}
\subsection{Excluding a complete minor}

\begin{proof}[Proof of Theorem~\ref{thm:complete}]
Suppose to the contrary that \(S\) is a strong clique of \(G\) with
\[
 |S|>(k-1)\Delta-(k-2).
\]
Let \(G_S=(V(G),S)\).
Then \((k-1)\Delta-|S|\le k-3\).
If \(S\) contained \(k\) disjoint edges, their endpoint pairs
would be disjoint connected branch sets, pairwise adjacent by the
strong clique property. This would give a \(K_k\)-minor, so
\(\nu(G_S)\le k-1\).

Since \(\Delta(G_S)\le\Delta\) and \(\Delta\ge2k\), the two terms in
\eqref{eq:cover-threshold} for \(G_S\) satisfy
\[
 (\nu(G_S)-1)\Delta(G_S)+3\le(k-2)\Delta+3
 \quad\text{and}\quad
 \nu(G_S)(2\nu(G_S)+1)\le(k-1)(2k-1),
\]
both strictly below
\((k-1)\Delta-(k-2)\).
Thus Lemma~\ref{lem:cover} gives a vertex cover \(U\) of \(G_S\)
of size \(\nu(G_S)\). If \(|U|\le k-2\), then
\(|S|\le |U|\Delta\le(k-2)\Delta\), contradicting
\(|S|>(k-2)\Delta+3\). Hence \(|U|=k-1\), and
\[
 e(G_S[U])\le e(G[U])\le (k-1)\Delta-|S|\le k-3.
\]
The complement \(\overline{G[U]}\) is connected. Otherwise, the vertex set
\(P\) of one of its components satisfies \(1\le |P|\le k-2\), and every vertex
in \(P\) is adjacent in \(G\) to every vertex in \(U\setminus P\). Thus
\(e(G[U])\ge |P|(k-1-|P|)\ge k-2\), a contradiction.

Take a spanning tree \(T\) of \(\overline{G[U]}\).
Note that each edge of \(S\) not inside \(U\) is counted by exactly one
of the sets \(A_v\), whereas an edge inside \(U\) is not counted.
Since \(V(T)=U\), we have
\[
 \begin{aligned}
 \sum_{v\in V(T)}(\Delta-|A_v|)&=(k-1)\Delta-|S|+e(G_S[U])\\
 &\le 2\bigl((k-1)\Delta-|S|\bigr)\le 2k-6<\Delta.
 \end{aligned}
\]
Thus, Lemma~\ref{lem:connected-set} gives \(W\subseteq V(G)\setminus U\)
such that \(G[W]\) is connected, \(|W|\le k-1\), and
\(W\cap A_v\ne\varnothing\) for every \(v\in U\).

If \((A_v\setminus W)_{v\in U}\) has distinct representatives \(x_v\), then
\(W\) and the \(k-1\) pairs \(\{v,x_v\}\) are pairwise disjoint. Each pair
spans an edge of \(S\), so the pairs are pairwise adjacent by the strong clique property.
Moreover, \(G[W]\) is connected and \(W\) is adjacent to every pair
because \(W\cap A_v\ne\varnothing\) for every \(v\in U\).
These sets are therefore the branch sets of a \(K_k\)-minor, a contradiction.

It remains to verify the hypothesis of Lemma~\ref{lem:representatives}
for \((A_v\setminus W)_{v\in U}\). For \(m=1\), the
required inequality follows from
\(\Delta-|W|\ge k+1>k-3\ge(k-1)\Delta-|S|\).
For \(2\le m\le k-1\), we have
\[
 \begin{aligned}
 m(\Delta-|W|-m+1)&\ge m(k+2-m)\\
 &\ge\min\{2k,3(k-1)\}>2\bigl((k-1)\Delta-|S|\bigr).
 \end{aligned}
\]
The endpoint bound uses the concavity of \(m(k+2-m)\) on
\([2,k-1]\). The right-hand side in Lemma~\ref{lem:representatives}
is at most \(2((k-1)\Delta-|S|)\) in this range. Thus
Lemma~\ref{lem:representatives} gives the required distinct representatives.

For equality, use Proposition~\ref{prop:construction} with parts
of sizes \(k-2\) and \(1\). The core contains \(k-1\) vertices and
\(k-2\) edges. Its largest part has size \(k-2\), smaller than
\(\delta(K_k)=k-1\), so the construction has no \(K_k\)-minor.
Its entire edge set is a strong clique of size \((k-1)\Delta-(k-2)\).
This is the construction of Cames van Batenburg
et~al.~\cite[p.~438]{CVBJKP22}.
\end{proof}

\subsection{Excluding a complete bipartite minor}

To prove Theorem~\ref{thm:bip}, we bound the orders of the components
of the complement of the graph on a cover. The following estimate
selects a tree in a large component and controls the contribution of
the degrees along its edges.

\begin{lemma}\label{lem:bip-tree}
Let \(s\ge2\) and \(r\ge2s-1\) be integers, and let \(G\) be a simple
graph on \(r\) vertices. If \(\overline G\) has a component of order
at least \(s\), then \(\overline G\) contains a tree \(T\) with \(s\)
vertices satisfying
\[
 \sum_{v\in V(T)}d_G(v)
 -\sum_{uv\in E(T)}\min\{d_G(u),d_G(v)\}\le e(G).
\]
\end{lemma}

\begin{proof}
If \(\delta(G)>r-s\), take a tree \(T\) on \(s\) vertices in \(\overline G\).
The \(r-s\) vertices of \(G\) outside \(V(T)\) contribute
at least \((r-s)\delta(G)\) to the degree sum \(2e(G)\). Also
\(T\) has \(s-1\) edges, each with minimum endpoint degree in \(G\)
at least \(\delta(G)\). Since \(\delta(G)\ge r-s+1\ge(r+1)/2\), we have
\(e(G)\le r(r-1)/2\le(r-1)\delta(G)\). Therefore,
\[
 \begin{aligned}
 \sum_{v\in V(T)}d_G(v)-\sum_{uv\in E(T)}\min\{d_G(u),d_G(v)\}
 &\le 2e(G)-(r-s)\delta(G)-(s-1)\delta(G)\\
 &=2e(G)-(r-1)\delta(G)\le e(G).
 \end{aligned}
\]

Now suppose \(\delta(G)\le r-s\). Choose a vertex \(w\) with
\(d_G(w)=\delta(G)\). It has \(r-1-\delta(G)\ge s-1\) neighbours
in \(\overline G\). Let \(P\subseteq N_{\overline G}(w)\) consist of \(s-1\) vertices of
smallest degree in \(G\), and let
\(Q=N_{\overline G}(w)\setminus P\). Let \(T\) be the star in
\(\overline G\) with centre \(w\) and leaf set \(P\). Since \(d_G(w)=\delta(G)\),
we have \(\min\{d_G(w),d_G(v)\}=\delta(G)\) for every \(v\in P\).
Therefore,
\[
 \begin{aligned}
 \sum_{v\in V(T)}d_G(v)-\sum_{uv\in E(T)}\min\{d_G(u),d_G(v)\}
 &=\delta(G)+\sum_{v\in P}d_G(v)-(s-1)\delta(G)\\
 &=\sum_{v\in P}d_G(v)-(s-2)\delta(G).
 \end{aligned}
\]
To prove that this expression is at most \(e(G)\), we use the degree sum
over the partition \(\{w\},P,Q,N_G(w)\):
\[
\begin{aligned}
 &2\left(\sum_{v\in P}d_G(v)-(s-2)\delta(G)\right)-2e(G)\\
 &\qquad=\sum_{v\in P}d_G(v)-\sum_{v\in Q}d_G(v)
          -\sum_{v\in N_G(w)}d_G(v)-(2s-3)\delta(G).
\end{aligned}
\]
Every vertex in \(P\) has degree at most that of every vertex in
\(Q\). If \(|Q|\ge |P|\), pair each vertex of \(P\) with a distinct
vertex of \(Q\). Then
\(\sum_{v\in P}d_G(v)-\sum_{v\in Q}d_G(v)\le0\), so
\[
 2(\sum_{v\in P}d_G(v)-(s-2)\delta(G))-2e(G)\le0.
\]

If \(|Q|<|P|\), pair each vertex \(q\in Q\) with a distinct vertex
\(p\in P\). Each pair contributes \(d_G(p)-d_G(q)\le0\) to
\(\sum_{v\in P}d_G(v)-\sum_{v\in Q}d_G(v)\).
The \(|P|-|Q|=2s+\delta(G)-r-1\) unpaired vertices in \(P\) are
nonadjacent to \(w\) in \(G\) and hence have degree at most \(r-2\). Since \(r\ge2s-1\) and \(\delta(G)\le r-s\le r-2\),
we obtain
\[
\begin{aligned}
 &2\left(\sum_{v\in P}d_G(v)-(s-2)\delta(G)\right)-2e(G)\\
 &\qquad\le (r-2s+1)(\delta(G)-r+2)-\sum_{v\in N_G(w)}d_G(v)
 \le 0.
\end{aligned}
\]
\end{proof}

\begin{lemma}\label{lem:components}
Let \(2\le s\le t\) be integers. Let \(G\) be
a \(K_{s,t}\)-minor-free graph of maximum degree \(\Delta\).
Let \(S\) be a strong clique in \(G\), and let \(U\) be a vertex
cover of \(G_S=(V(G),S)\) with \(|U|=s+t-1\). If
\[
 \Delta\ge |U|\Delta-|S|+s+1,\qquad
 |U|\left(\Delta-s-\frac{3(|U|-1)}{2}\right)>|U|\Delta-|S|,
\]
then every component of \(\overline{G[U]}\) has order at most \(s-1\).
\end{lemma}

\begin{proof}
Suppose that \(\overline{G[U]}\) has a component of order at least \(s\).
By Lemma~\ref{lem:bip-tree}, there is an \(s\)-vertex tree \(T\) in
\(\overline{G[U]}\) such that
\[
 \sum_{v\in V(T)}d_{G[U]}(v)
 -\sum_{uv\in E(T)}\min\{d_{G[U]}(u),d_{G[U]}(v)\}
 \le e(G[U]),
\]
as \(|U|=s+t-1\ge2s-1\).
Recall that \(A_v=N_{G_S}(v)\setminus U\) for \(v\in U\). Thus,
\[
 |A_v|+d_{G[U]}(v)\le d_G(v)\le\Delta.
\]
Each edge in \(S\setminus E(G_S[U])\) has exactly one endpoint in \(U\), so
\(\sum_{v\in U}|A_v|=|S|-e(G_S[U])\).
Hence,
\[
 \begin{aligned}
 \sum_{v\in V(T)}(\Delta-|A_v|-d_{G[U]}(v))
 &\le \sum_{v\in U}(\Delta-|A_v|-d_{G[U]}(v))\\
 &=|U|\Delta-|S|+e(G_S[U])-2e(G[U])\\
 &\le |U|\Delta-|S|-e(G[U]).
 \end{aligned}
\]
Adding the bound from Lemma~\ref{lem:bip-tree} gives
\[
 \begin{aligned}
 &\sum_{v\in V(T)}(\Delta-|A_v|)
 -\sum_{uv\in E(T)}\min\{d_{G[U]}(u),d_{G[U]}(v)\}\\
 &\qquad\le \bigl(|U|\Delta-|S|-e(G[U])\bigr)+e(G[U])
 =|U|\Delta-|S|<\Delta.
 \end{aligned}
\]
Therefore, by Lemma~\ref{lem:connected-set}, there is a set
\(W\subseteq V(G)\setminus U\) such that \(G[W]\) is connected, \(|W|\le s\),
and \(W\cap A_v\ne\varnothing\) for every \(v\in V(T)\).

If \((A_v\setminus W)_{v\in U}\) has distinct representatives \(x_v\), the pairs
\(\{v,x_v\}\) are disjoint from one another and from \(W\), and each spans an
edge of \(S\). The \(s\) pairs indexed by \(V(T)\) form one side of a \(K_{s,t}\)-minor; \(W\) and the other
\(t-1\) pairs form the other side. Pairs on opposite sides are adjacent
by the strong clique property. Also, \(G[W]\) is connected and each
\(v\in V(T)\) has a neighbour in \(W\cap A_v\). These branch sets give a \(K_{s,t}\)-minor, a contradiction.

Therefore, it remains to verify the hypothesis of Lemma~\ref{lem:representatives}.
Note that \(|W|\le s\) and
\[
 \min\{|U|\Delta-|S|,\binom m2\}\le\binom m2.
\]
Thus it suffices to show that
\[
 m(\Delta-s-m+1)-\binom m2
 =m\left(\Delta-s-\frac{3(m-1)}2\right)>|U|\Delta-|S|
 \quad (1\le m\le |U|).
\]
The left-hand side is concave in \(m\) and attains its minimum on
\([1,|U|]\) at an endpoint. The hypotheses give
\(\Delta-s>|U|\Delta-|S|\) at \(m=1\) and
\(|U|(\Delta-s-3(|U|-1)/2)>|U|\Delta-|S|\) at \(m=|U|\).
Thus Lemma~\ref{lem:representatives} gives the required representatives.
\end{proof}

\begin{proof}[Proof of Theorem~\ref{thm:bip}]
Suppose to the contrary that \(S\) is a strong clique in \(G\) with
\[
 |S|>(s+t-1)\Delta-e(G_{s,t}).
\]
Let \(G_S=(V(G),S)\). If \(S\) contained \(s+t\) disjoint edges,
their endpoint pairs would be disjoint connected branch sets.
Every two pairs would be adjacent by the strong clique property.
They would therefore give a \(K_{s+t}\)-minor, which contains
\(K_{s,t}\) as a subgraph. Hence \(\nu(G_S)\le s+t-1\).

Recall that \(\Delta\ge\Delta^*(s,t)\), where \(\Delta^*(s,t)\) is defined in \eqref{eq:threshold}.
Together with \(\Delta(G_S)\le\Delta\) and \(\nu(G_S)\le s+t-1\),
the lower bound on \(\Delta\) gives
\[
 (\nu(G_S)-1)\Delta(G_S)+3<|S|
 \quad\text{and}\quad
 \nu(G_S)(2\nu(G_S)+1)<|S|.
\]
Thus, by Lemma~\ref{lem:cover}, there is a vertex cover \(U\) of \(G_S\)
of size \(\nu(G_S)\).
If \(|U|\le s+t-2\), then \(|S|\le |U|\Delta\le(s+t-2)\Delta\),
contrary to \(|S|>(s+t-2)\Delta+3\), as \(\Delta-e(G_{s,t})\ge3\) by \eqref{eq:threshold}. Hence \(|U|=s+t-1\).

Note that every edge of \(S\) has an endpoint
in \(U\), and each edge of \(G[U]\) is counted twice in
\(\sum_{v\in U}d_G(v)\). Hence
\(|S|+e(G[U])\le \sum_{v\in U}d_G(v)\le |U|\Delta\).
As
\[
 |S|>(s+t-1)\Delta-e(G_{s,t})=|U|\Delta-e(G_{s,t}),
\]
we have \(e(G[U])<e(G_{s,t})\).

To obtain a contradiction, it remains to show that \(e(G[U])\ge e(G_{s,t})\).
As \(G[U]\) and \(G_{s,t}\) have the same order, this is equivalent to showing that
\(e(\overline{G[U]})\le e(\overline{G_{s,t}})\).

With \(|U|=s+t-1\), \eqref{eq:threshold} and the assumed lower bound on \(|S|\) give
\[
 \Delta\ge e(G_{s,t})+s\ge |U|\Delta-|S|+s+1.
\]
The inequalities \(\Delta\ge 2|U|+1+\lceil e(G_{s,t})/|U|\rceil\) and \(s\le(|U|+1)/2\) give
\[
 \begin{aligned}
 |U|\left(\Delta-s-\frac{3(|U|-1)}2\right)
 &\ge |U|\left(\frac{|U|+5}{2}-s+
                  \left\lceil\frac{e(G_{s,t})}{|U|}\right\rceil\right)\\
 &\ge 2|U|+e(G_{s,t})>|U|\Delta-|S|.
 \end{aligned}
\]
Thus, by Lemma~\ref{lem:components}, every component of
\(\overline{G[U]}\) has at most \(s-1\) vertices, and hence
\(\overline{G[U]}\) contains no path on \(s\) vertices. The exact path bound of Faudree and Schelp~\cite{FaudreeSchelpPaths}
is attained by the disjoint union of cliques of order \(s-1\) and at most
one smaller clique, which on \(|U|=s+t-1\) vertices is
\(\overline{G_{s,t}}\). Hence
\[
 e(G[U])=\binom{|U|}{2}-e(\overline{G[U]})
 \ge \binom{|U|}{2}-e(\overline{G_{s,t}})=e(G_{s,t}),
\]
a contradiction.

For equality, use \(G_{s,t}\) as the core in
Proposition~\ref{prop:construction}. Its largest part has size
\(s-1<\delta(K_{s,t})\), so the construction excludes \(K_{s,t}\) as
a minor. The construction has maximum degree \(\Delta\), since
\eqref{eq:threshold} gives \(\Delta>s+t-1\), and all its
\((s+t-1)\Delta-e(G_{s,t})\) edges form a strong clique.
\end{proof}

\section{Corollaries and sharpness}\label{sec:consequences}

We first give a common construction attaining the bounds in
Theorems~\ref{thm:complete} and~\ref{thm:bip}, then apply the bounds to
weakly chordal graphs.

\subsection{Consequences and extremal constructions}

For \(s=t\ge3\), the parts of \(G_{t,t}\) have sizes \(t-1,t-1,1\), so
\[
 e(G_{t,t})=(t-1)^2+2(t-1)=t^2-1.
\]
Substituting this value into~\eqref{eq:threshold} gives
\[
 \Delta^*(t,t)=\max\left\{4t-1+\left\lceil\frac{t^2-1}{2t-1}\right\rceil,\
 t^2+t-1\right\}.
\]
In particular, \(\Delta^*(3,3)=\max\{13,11\}=13\).
Since \(t^2-1\le (t-1)(2t-1)\), we have
\[
 4t-1+\left\lceil\frac{t^2-1}{2t-1}\right\rceil\le5t-2<t^2+t-1
 \qquad (t\ge4).
\]
Thus
\(\Delta^*(t,t)=t^2+t-1\) for \(t\ge4\).
Theorem~\ref{thm:bip} gives the sharp bound
\(\omega'_2(G)\le(2t-1)\Delta-(t^2-1)\) in these degree ranges.

The same construction gives equality in both theorems. We start
with a complete multipartite graph on a vertex set \(U\) and add
common neighbours to each part until every vertex of \(U\) has
degree \(\Delta\). We call the initial graph \(G^*[U]\) the
\emph{core} of the resulting graph \(G^*\).

\begin{proposition}\label{prop:construction}
Let $s_1,\ldots,s_m$ be positive integers with $m\ge2$ and
$r=\sum_{i=1}^m s_i$. For each integer $\Delta\ge r-\min_i s_i$,
there is a graph $G^*$ of maximum degree $\Delta$ whose entire edge set
is a strong clique and
\[
 e(G^*)=r\Delta-\sum_{1\le i<j\le m}s_i s_j.
\]
Moreover, if $G_0$ is a graph on $r+1$ vertices with $\delta(G_0)>\max_i s_i$,
then $G^*$ is $G_0$-minor-free.
\end{proposition}

\begin{proof}
Let \(U\) be the vertex set of a complete multipartite graph with
parts \(P_i\) of size \(s_i\) for \(1\le i\le m\). For each $i$, add
$\Delta-(r-s_i)$ vertices adjacent precisely to $P_i$, and denote
their set by $Z_i$. All vertices outside $U$ are mutually nonadjacent.
Let \(G^*\) be the resulting graph. Each vertex in \(P_i\) has degree \(r-s_i+|Z_i|=\Delta\).
Each vertex in \(Z_i\) has degree \(s_i\le r-\min_j s_j\le\Delta\),
since there is at least one other part.

To show that all edges form a strong clique, take two disjoint
edges. If both have endpoints outside \(U\), compare their endpoints
in \(U\). Endpoints in different parts are adjacent. If both are
in \(P_i\), both outside endpoints belong to \(Z_i\), and either
outside endpoint is adjacent to the other edge's endpoint in \(P_i\).
If one edge lies inside \(U\), its endpoints lie in different
parts. The other edge has an endpoint in \(U\), and this vertex
is adjacent to at least one endpoint of the first edge. Thus an edge
joins the two disjoint edges in every case.

We have \(\sum_{v\in U}d_{G^*}(v)=r\Delta\). It counts each edge within
\(U\) twice and every other edge once, since the vertices outside
\(U\) are independent. The core has \(s_i s_j\) edges between
parts \(P_i\) and \(P_j\) for each \(i<j\). Hence
\[
 e(G^*)=r\Delta-e(G^*[U])=r\Delta-\sum_{1\le i<j\le m}s_i s_j.
\]

Suppose $G^*$ contains $G_0$ as a minor, and take branch sets for that minor.
A branch set disjoint from $U$
would be a singleton, since it must induce a connected graph.
Its vertex would need a neighbour in each branch set corresponding
to a neighbour of the represented vertex of \(G_0\). These branch
sets are disjoint, so the singleton would need at least
\(\delta(G_0)\) distinct neighbours. Every vertex outside \(U\)
has degree at most \(\max_i s_i<\delta(G_0)\), so this is impossible.
Thus each of the \(r+1\) disjoint branch sets would have to contain
a vertex of the \(r\)-vertex set \(U\), which is impossible.
\end{proof}

Cames van Batenburg et~al.~\cite{CVBJKP22} start with
\(K_{k-2,\Delta}\) and attach \(\Delta-k+2\) leaves to one vertex
in its part of size \(\Delta\). For Theorem~\ref{thm:complete},
we obtain exactly the same graph by taking core parts of sizes
\(k-2\) and \(1\): the singleton core vertex and \(Z_1\) form the
part of size \(\Delta\), and \(Z_2\) consists of the attached leaves.
Theorem~\ref{thm:complete} supplies the matching upper bound.

For Theorem~\ref{thm:bip}, take \(G_{s,t}\) as the core instead.
Its largest part has size \(s-1<\delta(K_{s,t})\); hence the resulting
graph is \(K_{s,t}\)-minor-free and has strong clique number
\((s+t-1)\Delta-e(G_{s,t})\). When \(s=2\), \(G_{2,t}\) is a clique
and the added vertices are pendant neighbours, as in the hairy-clique
construction of Cames van Batenburg, Kang and Pirot~\cite{CVBKP19}.
When \(s\ge3\), the core is multipartite rather than complete:
each new vertex is adjacent to an entire part, so the new vertices
attached to a nonsingleton part are not leaves.

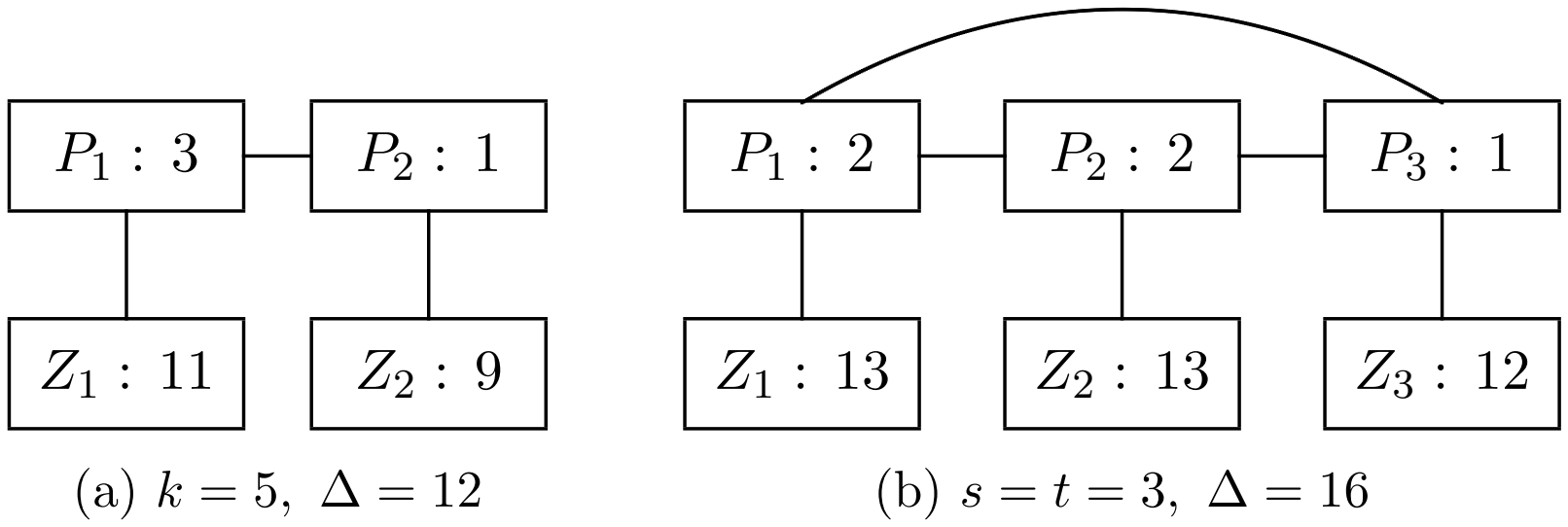
\begin{figure}[H]
\centering
\setlength{\unitlength}{0.86pt}
\begin{picture}(385,120)
\linethickness{0.65pt}
\put(71,82){\line(1,0){16}}
\put(223,82){\line(1,0){20}}
\put(295,82){\line(1,0){20}}
\qbezier(197,94)(269,136)(341,94)
\put(45,45){\line(0,1){25}}
\put(113,45){\line(0,1){25}}
\put(197,45){\line(0,1){25}}
\put(269,45){\line(0,1){25}}
\put(341,45){\line(0,1){25}}
\put(19,70){\framebox(52,24){\(P_1:\,3\)}}
\put(87,70){\framebox(52,24){\(P_2:\,1\)}}
\put(171,70){\framebox(52,24){\(P_1:\,2\)}}
\put(243,70){\framebox(52,24){\(P_2:\,2\)}}
\put(315,70){\framebox(52,24){\(P_3:\,1\)}}
\put(19,21){\framebox(52,24){\(Z_1:\,11\)}}
\put(87,21){\framebox(52,24){\(Z_2:\,9\)}}
\put(171,21){\framebox(52,24){\(Z_1:\,13\)}}
\put(243,21){\framebox(52,24){\(Z_2:\,13\)}}
\put(315,21){\framebox(52,24){\(Z_3:\,12\)}}
\put(79,6){\makebox(0,0){\small (a) \(k=5,\ \Delta=12\)}}
\put(269,6){\makebox(0,0){\small (b) \(s=t=3,\ \Delta=16\)}}
\end{picture}
\caption{Extremal graphs for Theorems~\ref{thm:complete} and~\ref{thm:bip}.}
\label{fig:extremal-constructions}

\end{figure}

Figure~\ref{fig:extremal-constructions} illustrates the two choices
of the core. Each box represents an independent set of
the indicated size; a line between two boxes represents all edges
between the two sets. The sets \(P_i\) form the core, and each \(Z_i\)
is joined only to \(P_i\). The graphs in (a) and (b) have \(45\) and
\(72\) edges, respectively. In both cases the entire edge set is a
strong clique.

\subsection{Applications to weakly chordal graphs}

A graph is weakly chordal if neither it nor its complement contains an
induced cycle of length at least five.
Cameron, Sritharan and Tang~\cite{CameronSritharanTang} showed that
\(L(G)^2\) is weakly chordal whenever \(G\) is weakly chordal.
Weakly chordal graphs are perfect~\cite{Hayward}. Hence
{\postdisplaypenalty=10000
\begin{equation}\label{eq:weak-coloring}
 \chi'_2(G)=\chi'_{2,f}(G)=\omega'_2(G)
\end{equation}
}\noindent for every weakly chordal graph \(G\). Here \(\chi'_{2,f}(G)=\chi_f(L(G)^2)\) is the fractional strong chromatic
index: it is the minimum total nonnegative weight on induced matchings
that covers each edge with weight at least one. The fractional equality follows from
\[
 \omega(L(G)^2)\le\chi_f(L(G)^2)\le\chi(L(G)^2).
\]

\begin{corollary}\label{cor:weak-coloring}
Let \(G\) be a weakly chordal graph of maximum degree \(\Delta\).
\begin{enumerate}
\renewcommand{\labelenumi}{(\roman{enumi})}
 \item If \(G\) is \(K_k\)-minor-free with \(k\ge5\) and
       \(\Delta\ge2k\), then
       \[
        \chi'_2(G)=\chi'_{2,f}(G)\le(k-1)\Delta-(k-2).
       \]
 \item If \(G\) is \(K_{s,t}\)-minor-free with \(2\le s\le t\) and
       \(\Delta\ge\Delta^*(s,t)\), then
       \[
        \chi'_2(G)=\chi'_{2,f}(G)\le(s+t-1)\Delta-e(G_{s,t}).
       \]
\end{enumerate}
Both bounds are attained for every choice of parameters in the stated ranges.
\end{corollary}

\begin{proof}
Since \(G\) is weakly chordal, \eqref{eq:weak-coloring} identifies both
strong chromatic indices with \(\omega'_2(G)\). The upper bounds in
(i) and (ii) therefore follow from Theorems~\ref{thm:complete}
and~\ref{thm:bip}, respectively.

To prove sharpness, let \(G^*\) be the graph constructed in the proof of
Proposition~\ref{prop:construction}, with core parts of sizes \(k-2\)
and \(1\) in (i), and with core \(G_{s,t}\) in (ii). We retain the notation
\(U\), \(P_i\), and \(Z_i\) from that proof. Proposition~\ref{prop:construction}
gives the minor exclusion, maximum degree and edge count in both cases.
It remains to show that \(G^*\) is weakly chordal.

We first show that \(G^*\) contains no induced cycle of length at least five.
If such a cycle contains a vertex of \(Z_i\), its two cycle
neighbours lie in \(P_i\). If the cycle lies entirely in \(U\),
the two cycle neighbours of any of its vertices must be
nonadjacent (otherwise they give a chord), so they lie in the
same part. In either case the cycle contains two vertices of
some \(P_i\). These vertices are nonadjacent and have the same
neighbours in \(G^*\), so they have the same two neighbours on
the induced cycle. This forces a cycle of length four.

In \(\overline{G^*}\), the vertices outside \(U\) form a clique
and the vertices in \(U\) induce the disjoint union of the cliques
on the parts \(P_i\). An induced cycle of length at least five
can use at most two vertices outside \(U\), and those two must be
consecutive if both are present. The cycle would therefore
contain three consecutive vertices of \(U\). They lie in the
same clique on a part \(P_i\), so the first and third are adjacent,
a chord. Thus \(G^*\) is weakly chordal. By \eqref{eq:weak-coloring}, both
strong chromatic indices equal \(\omega'_2(G^*)=e(G^*)\).
\end{proof}

In (i) the attaining construction is due to Cames van Batenburg
et~al.~\cite[p.~438]{CVBJKP22}. For \((s,t)=(2,2)\), (ii) gives
\(3(\Delta-1)\), the strong clique bound of Cames van Batenburg, Kang
and Pirot~\cite{CVBKP19} for \(C_4\)-free graphs, transferred to
strong edge-colouring on weakly chordal graphs by~\eqref{eq:weak-coloring}.
For \((s,t)=(2,3)\), (ii) gives \(4\Delta-6\), agreeing with the ordinary
strong edge-colouring bound of Qin, L\"u and Li~\cite{QinLuLi}, which
holds for all \(K_{2,3}\)-minor-free graphs with \(\Delta\ge3\).

Write \(\nu_{\mathrm{ind}}(G)\) for the largest size of an induced
matching, equivalently the independence number of \(L(G)^2\).
Faudree et~al.~\cite{FaudreeEtAl} proposed bounding
the number of edges by the induced matching number times a function
of the maximum degree. The next corollary gives sharp bounds of this
form for the weakly chordal graphs considered here.

\begin{corollary}\label{cor:edge-extremum}
Let \(G\) be a weakly chordal graph of maximum degree \(\Delta\).
\begin{enumerate}
\renewcommand{\labelenumi}{(\roman{enumi})}
 \item If \(G\) is \(K_k\)-minor-free with \(k\ge5\) and
       \(\Delta\ge2k\), then
       \[
        e(G)\le \nu_{\mathrm{ind}}(G)\bigl((k-1)\Delta-(k-2)\bigr).
       \]
 \item If \(G\) is \(K_{s,t}\)-minor-free with \(2\le s\le t\) and
       \(\Delta\ge\Delta^*(s,t)\), then
       \[
        e(G)\le \nu_{\mathrm{ind}}(G)\bigl((s+t-1)\Delta-e(G_{s,t})\bigr).
       \]
\end{enumerate}
Both bounds are sharp. If equality holds, then \(E(G)\) can be partitioned
into \(\nu_{\mathrm{ind}}(G)\) strong cliques of equal size.
\end{corollary}

\begin{proof}
By Cameron, Sritharan and Tang~\cite{CameronSritharanTang}, \(L(G)^2\) is weakly
chordal, so its complement is perfect. Consequently,
\[
 \chi(\overline{L(G)^2})=\omega(\overline{L(G)^2})=\nu_{\mathrm{ind}}(G).
\]
The colour classes of an optimal colouring of \(\overline{L(G)^2}\) partition
\(E(G)\) into \(\nu_{\mathrm{ind}}(G)\) strong cliques
(see also Busch, Dragan and Sritharan~\cite{BuschDraganSritharan}).
Each class has at most \(\omega'_2(G)\) edges, so
\[
 e(G)\le\nu_{\mathrm{ind}}(G)\omega'_2(G).
\]
Equality requires all classes to have the same size. The bounds in (i) and (ii) follow from
Theorems~\ref{thm:complete} and~\ref{thm:bip}, respectively.

For sharpness, take the disjoint union of any positive number of copies
of the corresponding \(G^*\) from the proof of Corollary~\ref{cor:weak-coloring}.
The union satisfies the same degree, minor and weak chordality conditions.
The edges of each copy form a strong clique attaining the relevant bound
on \(\omega'_2\), and a maximum induced matching contains one edge per copy.
Thus the bound is attained.
\end{proof}

\section*{Declaration of competing interest}
The authors declare that they have no known competing financial interests
or personal relationships that could have appeared to influence the work
reported in this paper.

\section*{Acknowledgments}
This work is supported by National Natural Science Foundation of China
(No.~12601647).

\section*{Data availability}
No data was used for the research described in the article.

\end{document}